\documentclass[11pt,reqno]{amsart} % 'reqno' places equation numbers on the right

\usepackage[utf8]{inputenc}   % Allow utf-8 input
\usepackage[OT1]{fontenc}      % Use 8-bit T1 fonts

\usepackage[margin=3cm]{geometry} % Standard elegant preprint margins
\usepackage[skip=0.5\baselineskip, indent=0pt]{parskip}

\usepackage{mathtools}        % Superior to and automatically loads amsmath
\usepackage{amssymb}          % Load before sansmathfonts to map symbols safely
\usepackage{esint}            % Extended contour integrals

\usepackage{sansmathfonts}    % Overhauls math to match text
\usepackage{lmodern}          % Scales text nicely
\theoremstyle{plain} % Italicized text (Theorems, Lemmas, Propositions)
\newtheorem{theorem}{Theorem}
\newtheorem{proposition}[theorem]{Proposition}
\newtheorem*{proposition*}{Proposition}
\newtheorem{lemma}[theorem]{Lemma}
\newtheorem{corollary}[theorem]{Corollary}

\theoremstyle{definition} % Upright text (Definitions, Remarks)

\newtheorem{remark}[theorem]{Remark}

\usepackage{booktabs}       % Professional-quality tables
\usepackage{placeins}
\usepackage{nicefrac}       % Compact symbols for 1/2, etc.
\usepackage{microtype}      % Microtypography
\usepackage[normalem]{ulem} % Underlining/striking out
\usepackage{enumerate}      % Custom lists
\usepackage{graphicx}       % Images
\usepackage{lipsum}         % Placeholder text
\usepackage{todonotes}      % Todo annotations
\setuptodonotes{inline, backgroundcolor=blue!40, bordercolor=blue}
\usepackage{url}            % Simple URL typesetting
\usepackage{hyperref}       % Hyperlinks
\hypersetup{hidelinks,
pdftitle={Equidistribution of point processes on compact manifolds for p-Wasserstein metrics},
pdfauthor={Pablo García Arias}
}
\usepackage{doi}            % Converts DOI numbers to hyperlinked URLs
\usepackage{cleveref}       % Smart cross-referencing (MUST be after hyperref/doi)

\usepackage[backend=biber, style=ieee, sorting=nyt, citestyle=numeric-comp]{biblatex}
\DeclarePairedDelimiter{\norm}{\lVert}{\rVert} 
\usepackage[sans]{dsfont}
\newcommand{\carac}{\mathds{1}}

\newcommand{\Var}{\operatorname{Var}}
\newcommand{\Vol}{\operatorname{Vol}}
\newcommand{\sinc}{\operatorname{sinc}}

\makeatletter

\renewcommand{\section}{\@startsection{section}{1}{\z@}%
  {-3.5ex \@plus -1ex \@minus -.2ex}%   % Space before the section
  {2.3ex \@plus .2ex}%                  % Space after the section (forces line break)
  {\normalfont\Large\bfseries\sffamily}} % Large, Bold, Left-aligned Sans-serif

\renewcommand{\subsection}{\@startsection{subsection}{2}{\z@}%
  {-3.25ex\@plus -1ex \@minus -.2ex}%  % Space before the subsection
  {1.5ex \@plus .2ex}%                 % Space after the subsection (forces line break)
  {\normalfont\large\bfseries\sffamily}} % Large, Bold, Left-aligned Sans-serif

\renewcommand{\@secnumfont}{\bfseries\sffamily}

\makeatother

\title[\rmfamily Equidistribution on compact manifolds for $p$-Wasserstein metrics]{\rmfamily Equidistribution of point processes on compact manifolds for $p$-Wasserstein metrics}
\author{\rmfamily Pablo García Arias}
\address{Departament de Matemàtiques i Informàtica, Universitat de Barcelona}
\email{pablo.garcia.arias@ub.edu}
\thanks{I would like to thank Joaquim Ortega-Cerdà for his insights during the writing of this paper.}
\subjclass[2020]{Primary 60G55; Secondary 49Q22}
\keywords{Wasserstein distance, Spherical ensemble, Harmonic ensemble, Determinantal Point Process}

\begin{document}

\begin{abstract}
	The object of study is the equidistribution of several point processes on compact manifolds measured by the expected $p$-Wasserstein distance. The key idea is to divide the manifold into regions that are ``close enough'' to a flat cube, which allows us to exploit the advances on the problem in the Euclidean setting. The main contributions are to the spherical and harmonic ensembles, the zero set of the spherical Gaussian Analytic Function, and more general DPPs on both the torus $ \mathbb{T}^2 $ and manifolds of dimension $ d\geq 3 $. In all cases the technique is able to obtain sharp rates.
\end{abstract}

\maketitle % In amsart, this MUST go after the abstract

\section{Introduction}
Point processes are the mathematical tool to model unordered collections of random points. They are used to construct empirical measures, generalizing the classical Monte Carlo method. An especially relevant class of point processes is the one of Determinantal Point Processes (DPPs), as they often appear in Random Matrix Theory and Mathematical Physics. 

In contrast with independent random points, the points from a DPP have an intrinsic repulsion between them. Intuitively, this should make the points more uniformly distributed, as clusters are more unlikely. Describing and quantifying this effect has been a topic of study in recent years, with several ways of doing so. This paper focuses on the Wasserstein distance $W_p$, a metric that quantifies the convergence of probability measures via Optimal Transport.

The contributions of this manuscript are mainly twofold. Firstly, we translate the scheme of \cite{butez2026wassersteindistancehyperuniformpoint}, based on a multi-scale argument, from a Euclidean square to general compact Riemannian manifolds. This is explained in detail in Section~\ref{sec:Wp-bounds}. Secondly, we apply it to several families of point processes. In all cases we obtain sharp asymptotics of the order $ N^{- \frac{1}{d} } $ for all $ p\geq 1 $. 

The families of point processes studied are the following: the spherical ensemble and the zero set of the spherical GAF on $ \mathbb{S}^2 $; the harmonic ensemble on compact Riemannian manifolds; finite projection DPPs, with \textit{approximately constant} first intensity, on compact Riemannian manifolds of dimension $ d \geq3 $; and variations of the harmonic ensemble on the torus $ \mathbb{T}^2 $.

The improvements with respect to the previous literature are several. The known results are for $ p=1 $ or $ p=2 $, this is the case of the spherical ensemble in~\cite{beta_ensembles} and~\cite{borda2023riesz, arias2024equidistributionpointsharmonicensemble} respectively.  The spherical GAF, the finite projection DPPs in dimension $ d\geq 3 $ and the variations of the harmonic ensemble were also studied in~\cite{arias2024equidistributionpointsharmonicensemble}. For the harmonic ensemble, the literature consisted of sharp rates on the sphere and torus~\cite{borda2023riesz}, the projective spaces and homogeneous manifolds with $ d\geq 3 $~\cite{arias2024equidistributionpointsharmonicensemble}; and non-sharp rates for the remaining cases, general surfaces and non-homogeneous manifolds (of any dimension). Hence, the results for the harmonic ensemble are new on general manifolds.
\section{Background}
Throughout this paper, $ \mathbf{M} $ will denote a compact connected Riemannian manifold without boundary of dimension $ d \geq 2 $. Its normalized volume form will be denoted by $ \sigma $. 

\subsection{Point Processes}

A simple point process is a random variable $ (\chi, \mathbb{P}) $ whose output is a discrete subset of $ \mathbf{M} $. It is often thought of as $ \chi = \left\{ x_1, x_2, \dots, x_N \right\} $, with the understanding that it is a random collection of points. They are characterized in terms of the joint intensities $ \rho_k : \mathbf{M}^k \rightarrow [0, +\infty) $, as they satisfy that for any measurable function $ f: \mathbf{M}^k \rightarrow \mathbb{C} $,
\begin{equation*}
	\mathbb{E} \sum_{x_1, \dots, x_k \text{  distinct}} f(x_1, \dots, x_k) = \int f(x_1, \dots, x_k)  \rho_k(x_1, \dots, x_k) d \sigma(x_1)\dots d \sigma(x_k) .
\end{equation*}
The sum inside the expectation is called a statistic of the process. A particularly common case is the one of linear statistics $ \sum_{n=1}^N f(x_n) $.

Here the points drawn from a point process are identified with their empirical measure, normalized to be a probability. That is, if $ \chi = \left\{ x_1, \dots, x_N \right\}  $ we write 
\begin{equation*}
	\mu_N \coloneqq \frac{1}{N} \sum_{n=1}^N \delta_{x_n}.  
\end{equation*}
We reserve this letter $ \mu_N $ to mean this. Notice that this is a random measure, whose expectation is $ \mathbb{E} \mu_N = \frac{1}{N} \rho_1 \sigma  $.

A determinantal point process (DPP) is a point process whose joint intensities are given by a determinant $ \rho_k(x_1 , \dots , x_k) = \det ( K(x_i,x_j))_{i,j = 1}^k $ for some kernel $ K: \mathbf{M}\times \mathbf{M} \rightarrow \mathbb{C} $, with respect to some background measure that unless stated otherwise is assumed to be the normalized volume $ \sigma $.

In this work it is assumed that the kernel is Hermitian and locally square integrable. When $ K $ is the reproducing kernel of an $ N $-dimensional subspace of $ L^2(\sigma) $, we say that its DPP is a (finite) projection DPP. Then, the variance of linear statistics has the handy formula
\begin{equation*}
	\Var \left( \sum_{n=1}^N f(x_n) \right) = \frac{1}{2} \iint \left| f(x) - f(y) \right|^2 |K(x, y)|^2 d\sigma(x)d\sigma(y).   
\end{equation*}
For general point processes, the variance can be written as
\begin{equation*}
	\Var \sum_{j=1}^N f(x_j) = \int |f|^2 \rho_1 \, d\sigma + \iint f(x) \overline{f(y)} \left( \rho_2(x,y) - \rho_1(x)\rho_1(y) \right) d\sigma \, d\sigma.
\end{equation*}
We consider the especially relevant linear statistic of the number of points in a given measurable set $ B \subset \mathbf{M} $,
\begin{equation*}
    N_B \coloneqq \# \left\{ x_n \in B \right\} = N \mu_N(B). 
\end{equation*}

Let $ P: \mathbb{S}^2 \setminus \{\mathbf{n} \} \rightarrow \mathbb{C} $ be the stereographic projection from the north pole to the complex plane. The spherical ensemble is the DPP on $ \mathbb{S}^2 $ with kernel
\begin{equation*}
	K_N(x, y) =N \frac{(1+P(x)\overline{P(y)})^{N-1}}{(1+|P(x)|^{2})^{ \frac{N-1}{2} }  (1+|P(y)|^{2})^{ \frac{N-1}{2} } } 
\end{equation*}
with respect to $ \sigma $. It has a fixed number of $ N $ points. Another way of constructing this point process is to consider two $ N\times N $ matrices $ A, B $ with independent identically distributed complex Gaussians as entries, for which one considers $ z_1, \dots, z_N $ the eigenvalues of $ A^{-1} B $. When lifted to the sphere through $ P^{-1} $, one obtains the same law as the spherical ensemble.

Another important DPP is the harmonic ensemble. Consider the orthonormal basis of eigenfunctions of the Laplacian $ \Delta \phi_k = - \lambda_k^2 \phi_k $, normalized with $ \norm{\phi_k}_{L^2} = 1 $. Then the harmonic ensemble is the family of DPPs with kernel
\begin{equation*}
	K_L(x, y) = \sum_{\lambda_k \leq L} \phi_k(x) \overline{\phi_k(y)}.
\end{equation*}
This is a DPP with a fixed number of points $ N $, whose behaviour is determined by Weyl's law $ N = N(L) =  C_d \Vol(\mathbf{M}) L^d + O(L^{d-1}) $. There is also a local version (see \cite{Hormander_1968}) of the form
\begin{equation}\label{eq:LocalWeyl}
	K_L(x, x) = N + O\left( N^{1 - \frac{1}{d} } \right). 
\end{equation}
By subtracting this expression at $ L = m $ and $ L=m+1 $, combined with Weyl's law, we also obtain this other estimate
\begin{equation}\label{eq:LocalWeyl2}
	\sum_{m \leq \lambda_j < m+1} \left| \phi_j(x) \right|^2 = O\left( (1+m)^{d-1} \right).  
\end{equation}

On the torus $ \mathbb{T}^2 = \mathbb{R}^2 / \mathbb{Z}^2 $, the eigenfunctions are given by $ \phi_k(x) = e^{2 \pi i \langle k, x \rangle} $ for $ k\in \mathbb{Z}^2 $. The corresponding frequency is $ \lambda_k = 2 \pi \norm{k}_{2} $, so the harmonic ensemble has a kernel summing over the eigenfunctions with $ 2 \pi \norm{k}_{2} \leq L $. A natural variation of the DPP would then be to consider other norms, for instance $ \ell^p $ norms. In full generality, let $ \norm{\cdot} $ be a norm on $ \mathbb{R}^2 $, we can consider the projection DPP with kernel 
\begin{equation*}
	K_L(x, y) = \sum_{\norm{k} \leq L} e^{2\pi i \langle k, x-y\rangle}.
\end{equation*}

A Gaussian Analytic Function (GAF) is a random analytic function $ f: \Lambda \rightarrow \mathbb{C} $, $ \Lambda \subset \mathbb{C} $, with distribution such that for any collection of points $ z_1, \dots, z_k \in \Lambda $ the random vector $ (f(z_1), \dots, f(z_k)) $ has the law of a $ k $-dimensional complex Gaussian. The covariance kernel of this vector induces an associated covariance kernel $ K: \Lambda \times \Lambda \rightarrow \mathbb{C} $. 

There are mainly three important families of GAFs, depending on the choice of $ \Lambda $ and the invariance under the symmetries of $ \Lambda $.
\begin{itemize}
	\item The planar GAF considers $ \Lambda = \mathbb{C} $.
	\item The hyperbolic GAF is on $ \mathbb{D} $.
	\item The spherical GAF is on  $ \mathbb{C} \cup \left\{ \infty \right\} \cong \mathbb{S}^2  $.
\end{itemize}
Here we study the last case, also known as the elliptic random polynomials. It corresponds to taking the random function 
\begin{equation*}
	f_N(z) = \sum_{n=0}^{N} a_n \sqrt{\binom{N}{n}} z^n, \qquad a_n \sim N_\mathbb{C}(0, 1) \text{  independent}.
\end{equation*}
The point process considered is formed by the roots of the random polynomial $ f_N(z) $. As the parameter $ N\in \mathbb{Z}_+ $ increases, so does the number of points. They are invariant in distribution under the rotations of the sphere, so it is natural to lift them to $ \mathbb{S}^2 $ through the stereographic projection. When this is the case, it is natural to use a notation like $ z_n \in \mathbb{C} \mapsto x_n \in \mathbb{S}^2 $.   

The first intensity (w.r.t. Lebesgue) is given by the Edelman--Kostlan formula
\begin{equation*}
    \rho_1(z) = \frac{1}{4 \pi} \Delta \log K(z, z).
\end{equation*}
In our case, the kernel is $ K(z, w) = (1+z\overline{w})^{N} $, which makes $ \rho_1(z) = \frac{N}{\pi (1+|z|^2)^2} $. If we see the point process on the sphere, we have $ \rho_1 = N  $ (w.r.t. the normalized volume $ \sigma $).

\subsection{Wasserstein distance}

Given two finite measures $ \mu $ and $ \nu $ on $ \mathbf{M} $ the Wasserstein distance is defined via optimal transport as 
\begin{equation*}
	W_p(\mu ,\nu) = \left( \inf \int_{\mathbf{M} \times \mathbf{M}} d(x, y)^p d \pi (x, y) \right)^{ \frac{1}{p} }, 
\end{equation*}
where the infimum is taken over all finite measures on $ \mathbf{M} \times \mathbf{M} $ having $ \mu $ and $ \nu $ as marginals. These measures are called transport plans. When there are no transport plans, that is, when their masses differ $ \mu(\mathbf{M}) \neq \nu(\mathbf{M}) $, we define the Wasserstein distance as $ + \infty $. 

For any $ p\geq 1 $, this is an extended metric over the space of finite measures with finite $ p $-moment. Furthermore, if we consider the subset of probability measures, then the Wasserstein metric generates the weak topology: a sequence of probabilities $ \mu_N $ has a limit $ \mu $ satisfying $ W_p (\mu_N, \mu) \to 0 $ if and only if for any continuous function $ f $ on $ \mathbf{M} $ we have
\begin{equation*}
    \int f d \mu_N \to \int f d \mu.
\end{equation*}

A detailed explanation on the Wasserstein metric can be found in \cite{villani_2009}. With respect to its connection with point processes, there is a growing literature researching it, so let us focus on the results more related to this manuscript. 

There is a classical lower bound for comparing purely atomic measures and the uniform one. If we have any $ N $ points $ x_1, x_2, \dots, x_N \in \mathbf{M}$ then
\begin{equation*}
	W_p \left( \frac{1}{N} \sum_{n=1}^N \delta_{x_n}, \sigma \right) \gtrsim N^{- \frac{1}{d} }. 
\end{equation*}
When considering random points, the best-known example is that of independent identically distributed points (i.i.d. points for short). Several papers show that, in many cases, they satisfy the asymptotic
\begin{equation*}
    \mathbb{E} W_p  \left( \frac{1}{N} \sum_{n=1}^N \delta_{x_n}, \sigma \right) \sim \begin{cases}
	    \displaystyle\frac{\sqrt{\log N}}{\sqrt{N}}  & \text{if $d=2$} \\[1em]
	    \displaystyle N^{- \frac{1}{d} }  & \text{if $d\geq 3$}
    \end{cases}
\end{equation*}
For $ p =2 $ it is even known that $ \lim \frac{N}{\log N} \mathbb{E} W^2_2  \left( \frac{1}{N} \sum_{n=1}^N \delta_{x_n}, \sigma \right) = \frac{\Vol(\mathbf{M})}{4 \pi}  $, as seen in \cite{ambrosio_stra_trevisan_2018}.

As we can see, the critical dimension is $ d=2 $. For other more complex point processes, the results in the literature often determine only the order of magnitude, not the limiting constant. This is the case of the papers \cite{beta_ensembles, borda2023riesz, arias2024equidistributionpointsharmonicensemble} mentioned in the introduction. In the Euclidean setting, besides the work of \cite{butez2026wassersteindistancehyperuniformpoint} for hyperuniform point processes, papers like \cite{jalowyCircularLaw, garciaarias2026quantitativeequidistributioneigenvaluesrandom} study random normal matrices.
\section{Main results}\label{sec:main}

The results follow the general scheme of \cite{butez2026wassersteindistancehyperuniformpoint}, which allows one to transform bounds on the number variance into bounds on the expected Wasserstein distance. We apply it to the point processes introduced before. For the sphere, it applies to both the spherical ensemble and the zero set of the spherical GAF.

\begin{theorem}\label{thm:spherical}
    Let $ x_1, \dots, x_N \in \mathbb{S}^2 $ be drawn from the spherical ensemble. Then for $ p \geq 1 $ we have
    \begin{equation*}
	    \mathbb{E} W_p \left( \mu_N, \sigma \right) \lesssim \frac{1}{\sqrt{N}}. 
    \end{equation*}
\end{theorem}
\begin{theorem}\label{thm:GAF}
    Let $ x_1, \dots, x_N \in \mathbb{S}^2 $ be the zeros of the spherical GAF $ f_N $, lifted to the sphere. Then for $ p \geq 1 $ we have
    \begin{equation*}
	    \mathbb{E} W_p \left( \mu_N, \sigma \right) \lesssim \frac{1}{\sqrt{N}}. 
    \end{equation*}
\end{theorem}

In general manifolds, we can consider the harmonic ensemble. 

\begin{theorem}\label{thm:harmonic}
    Let $ x_1, \dots, x_N $ be drawn from the harmonic ensemble on a compact Riemannian manifold without boundary $ \mathbf{M} $ of dimension $ d \geq 2 $. Then for $ p \geq 1 $ the expected Wasserstein distance is bounded by
    \begin{equation*}
	    \mathbb{E} W_p \left( \mu_N, \sigma \right) \lesssim N^{- \frac{1}{d} }. 
    \end{equation*}
\end{theorem}
For high-dimensional manifolds, we also have the bound for general DPPs.
\begin{theorem}\label{thm:highdimension}
	Let $ \mathbf{M}  $ be a compact Riemannian manifold without boundary of dimension $ d\geq 3 $, and consider a projection DPP with kernel $ K_N(x, y) $ satisfying $ \left| K_N(x, x) - N  \right| \leq C N^{1 - \frac{1}{d} }  $. Then for $ p \geq 1 $
	\begin{equation*}
		\mathbb{E} W_p (\mu_N, \sigma) \lesssim N^{- \frac{1}{d}}.
	\end{equation*}
\end{theorem}

On the torus, we can also consider the generalizations of the harmonic ensemble.
\begin{theorem}\label{thm:torus}
	Let $ \norm{\cdot} $ be a norm on $ \mathbb{R}^2 $, and consider the kernel
    \begin{equation*}
	    K_L (x, y) = \sum_{\norm{k} \leq L} e^{2 \pi i \langle k, x-y \rangle}.
    \end{equation*}
    If $ x_1, \dots, x_N \in \mathbb{T}^2$ are drawn from the DPP with kernel $ K_L $, then for $ p\geq 1 $,
    \begin{equation*}
	    \mathbb{E} W_p \left( \mu_N, \sigma \right) \lesssim \frac{1}{\sqrt{N}}. 
    \end{equation*}
\end{theorem}

\section{Proofs}

\subsection{Wasserstein distance bounds}\label{sec:Wp-bounds}
The main tool to bound the $ W_p $ distance is going to be a multi-scale argument, which consists of dyadic partitions that are used to interpolate between the two measures. Namely, this is the approach followed in \cite{butez2026wassersteindistancehyperuniformpoint} on the square $ [0, \sqrt{N}]^2$ in their Theorem 2. After rescaling the square and normalizing, the result states the following.

\begin{theorem} [{\cite[Theorem 2]{butez2026wassersteindistancehyperuniformpoint}\label{thm:Theorem2}}]
	Fix $ p\geq 1$ and consider a real number $ \Lambda \geq 1 $. Let $ \mu_\Lambda $ be a random measure on the square $ [0,1]^2 $ such that the following conditions hold:
\begin{enumerate}
	\item There exists a monotone function $ g: [1, \Lambda] \to (0, \infty) $ such that for any square $ B \subset [0, 1]^2 $ with area $ |B| \geq \frac{1}{\Lambda}  $,
		\begin{equation*}
			\mathbb{E} \left[ |\mu_\Lambda(B) - \mathbb{E}\mu_\Lambda(B)|^p \right] \leq \Lambda^{- \frac{p}{2} } |B|^{ \frac{p}{2} } g\left( \Lambda|B| \right)^p. 
		\end{equation*}
	\item There exist two constants $ a\in (0,1] $ and $ A\in [1, \infty) $ such that for any square $ B \subset [0,1]^2 $
	\begin{equation*}
	    a |B| \leq \mathbb{E} \left[ \mu_\Lambda (B) \right] \leq A |B|. 
	\end{equation*}
	This is equivalent to the requirement that $ \mathbb{E} [\mu_\Lambda] $ has density with respect to the Lebesgue measure bounded above by $ A $ and below by $ a $.
	\end{enumerate}
	Let $ M = \mu_\Lambda([0,1]^2) $. Then there exists a constant $ C_p $ (depending only on $ p $) such that
	\begin{equation*}
		\mathbb{E}\left[ W_p^p \left( \mu_\Lambda, \frac{M}{\mathbb{E} M} \mathbb{E}\mu_\Lambda  \right)  \right] \leq \left( C_p a^{1-2p}A^p \right) \Lambda^{- \frac{p}{2} } \left( 1 + g(1)+g(\Lambda) + \int_1^{\Lambda} \frac{g(y)}{y} dy  \right)^p.
	\end{equation*}
\end{theorem}

As they note, this result becomes more interesting when the function $ g $ is integrable in the sense $ \int_1^\infty g(y) \frac{dy}{y} < \infty $, as in this case the bound is sharp. A particularly notable case of this is $ g(y)= y^{- \varepsilon} $ for any $ \varepsilon>0 $.

The argument holds in any dimension after applying minor modifications, so there is also the general result.
\begin{theorem}[{\cite[Theorem 4]{butez2026wassersteindistancehyperuniformpoint}\label{thm:Theorem4}}] 
	Fix $ p\geq 1$ and consider a real number $ \Lambda \geq 1 $. Let $ \mu_\Lambda $ be a random measure on the cube $ [0,1]^d $ such that the following conditions hold:
\begin{enumerate}
	\item There exists a monotone function $ g: [1, \Lambda] \to (0, \infty) $ such that for any cube $ B \subset [0, 1]^d $ with volume $ |B| \geq \frac{1}{\Lambda}  $, it holds that
		\begin{equation*}
			\mathbb{E} \left[ |\mu_\Lambda(B) - \mathbb{E}\mu_\Lambda(B)|^p \right] \leq \Lambda^{- \frac{p}{d} } |B|^{ \frac{p(d-1)}{d} } g\left( \Lambda|B| \right)^p. 
		\end{equation*}
	\item There exist two constants $ a\in (0,1] $ and $ A\in [1, \infty) $ such that for any cube $ B \subset [0,1]^d $
	\begin{equation*}
	    a |B| \leq \mathbb{E} \left[ \mu_\Lambda (B) \right] \leq A |B|. 
	\end{equation*}
	This is equivalent to the requirement that $ \mathbb{E} [\mu_\Lambda] $ has density with respect to the Lebesgue measure bounded above by $ A $ and below by $ a $.
	\end{enumerate}
	Let $ M = \mu_\Lambda([0,1]^d) $. Then there exists a constant $ C_{p,d} $  such that
	\begin{equation*}
		\mathbb{E}\left[ W_p^p \left( \mu_\Lambda, \frac{M}{\mathbb{E} M} \mathbb{E}\mu_\Lambda  \right)  \right] \leq \left( C_{p, d} a^{1-2p}A^p \right) \Lambda^{- \frac{p}{d} } \left( 1 + g(1)+g(\Lambda) + \int_1^{\Lambda} \frac{g(y)}{y} dy  \right)^p.
\end{equation*}
\end{theorem}

The key technique required to prove these results is a series of partitions of $ [0,1]^d $ into dyadic cubes. For instance, in dimension $ 2 $ it would be $ \left\{ R^k_{i, j}\coloneqq \left[ \frac{i-1}{2^k}, \frac{i}{2^k}   \right]\times \left[ \frac{j-1}{2^k}, \frac{j}{2^k}   \right] \;:\; i,j = 1, 2, \dots, 2^k   \right\}  $ for $ k=0, 1, \dots $. This way, instead of comparing $ \mu_\Lambda $ and $ \frac{M}{\mathbb{E} M } \mathbb{E} \mu_\Lambda  $ directly, we consider  the intermediate measures: 
\begin{equation*}
	\lambda_0 = \mu_\Lambda([0,1]^2) \frac{\mathbb{E} \mu_\Lambda}{\mathbb{E} \mu_\Lambda([0, 1]^2)} , \; \lambda_1 = \sum_{i,j = 1}^{2} \mu_\Lambda (R_{i, j}^1) \frac{\mathbb{E}\mu_\Lambda|_{R_{i, j}^1}}{\mathbb{E} \mu_\Lambda(R_{i, j}^1)}, \;  \lambda_k = \sum_{i,j = 1}^{2^k} \mu_\Lambda (R_{i, j}^k) \frac{\mathbb{E}\mu_\Lambda|_{R_{i, j}^k}}{\mathbb{E} \mu_\Lambda(R_{i, j}^k)}.
\end{equation*}

The main advantage now is that to compare $ \lambda_k $ and $ \lambda_{k+1} $ one can study the measures in each region $ R_{i, j}^k $ separately. This is coupled with estimates of the Wasserstein distance $ W_p $ in terms of $ L^p $ norms.

Although we could translate this technique to a general manifold, the nice symmetry of an iterative partition of a square would be lost, and the geometry of the concrete manifold would play a critical role. For this reason, I have found that it is actually less delicate to split the manifold into several regions that are close enough to the Euclidean square so that we can translate the problem to the plane, and then apply the previous results. Let's illustrate this in the case of the sphere. 

Consider the cube $ [-1,1]^3 $ circumscribed about the sphere $ \mathbb{S}^2 = \left\{  x^2+y^2+z^2 = 1 \right\}  $. Then, project $ \mathbb{S}^2 $ radially onto the cube, so that each face of the cube corresponds to a region of the sphere. This divides the sphere into six regions:
\begin{align*}
	R_1 = \left\{ z \geq \max( |x|, |y| ) \right\}, && 
	R_2 = \left\{ y \geq \max( |x|, |z| ) \right\} ,&&
    R_3 = \left\{ x \geq \max( |y|, |z| ) \right\} , \\
	R_4 = \left\{-z \geq \max( |x|, |y| ) \right\} , &&
	R_5 = \left\{-y \geq \max( |x|, |z| ) \right\} , &&
    R_6 = \left\{-x \geq \max( |y|, |z| ) \right\} .
\end{align*}
Then we can construct a map $ T: R_1 \to [0, 1]^2 $ by projecting radially to the plane $ z=1 $ and rescaling $ [-1,1]^2 \to [0,1]^2 $. The other regions are treated similarly. This map $ T $ is then bi-Lipschitz, so $ W_p (\mu, \nu) \approx W_p (T_{\#} \mu, T_{\#} \nu)$. It also has bounded Jacobian, so $ T_{\#} (\sigma|_{R_1}) $ is an absolutely continuous measure bounded below and above with respect to Lebesgue. These two properties will guarantee that when applying Theorem~\ref{thm:Theorem2} the two conditions are well preserved.

More generally, we have the following result.

\begin{lemma}\label{lem:partitions}
	Given a compact Riemannian manifold $ \mathbf{M} $, there is a finite number of maps $ F_j: R_j \to [0,1]^d $, $ j=1, 2, \dots, m=m(\mathbf{M}) $ where $ F_j $ is a bi-Lipschitz bijection with Jacobian bounded below and above $ c_0 < |J_{F_j}| < c_1  $. The regions $ R_j $ are closed connected sets with $ \mathbf{M} = \bigcup_j R_j $ and their intersections have zero volume $ \sigma (R_i \cap R_j) = 0 $ if $ i \neq j $.
\end{lemma}

\begin{theorem}\label{thm:WpManifolds}
	Fix $ p\geq 1 $ and let $ \mu_\Lambda $, $ \Lambda \geq 1 $, be a random probability measure on a compact Riemannian manifold $ \mathbf{M} $ of dimension $ d $.

	Consider the following family of sets $ \mathcal{P} = \mathcal{P}_\Lambda $: $ B \in \mathcal{P} $ if it is the preimage $ B = F_j^{-1}(S) $ under one of the previous maps $ F_j $ of a cube $ S \subset [0,1]^d $ of volume $ \frac{1}{\Lambda} \leq |S| \leq 1 $.

    Assume the following hypotheses:
    \begin{enumerate}
	    \item There exists a function $ g:[a_\mathbf{M}, +\infty) \to (0, \infty)$ monotone such that for any set $ B \in \mathcal{P} $ we have the inequality
		    \begin{equation*}
			    \mathbb{E} \left[ \left| \mu_\Lambda(B) -\mathbb{E} \mu_\Lambda(B) \right|^p  \right] \leq \Lambda^{- \frac{p}{d} } \sigma(B)^{ \frac{p(d-1)}{d} } g\left( \Lambda \sigma(B) \right)^p.
		    \end{equation*}
	    \item The expected density is close to the uniform probability $ \mathbb{E} \mu_\Lambda = h_\Lambda \sigma $,  $ \norm{h_\Lambda - 1}_{\infty} \leq C \Lambda^{- \frac{1}{d} } $.
    \end{enumerate}
    Then, the expected Wasserstein distance is bounded by
    \begin{equation*}
        \mathbb{E} \left[ W_p^p \left( \mu_\Lambda, \sigma \right)  \right] \leq C_0 \Lambda^{- \frac{p}{d} } \left( 1 + g(C_1) + g(C_1 \Lambda) + \int_1^{\Lambda} g(C_1 y) \frac{dy}{y}  \right)^p.  
    \end{equation*}
    The constant $ C_0 $ depends on $ p $, the manifold $ \mathbf{M} $, and the constants relating $ \mathbb{E} \mu_\Lambda $ and $ \sigma $.
\end{theorem}
\begin{remark}
	The constants $ 0 < a_\mathbf{M} \leq 1 \leq A_\mathbf{M} $ are defined so that $ a_\mathbf{M} |S| \leq \sigma(F^{-1}_j(S)) \leq A_\mathbf{M} |S| $ for all $ j $ and all cubes $ S \subset [0, 1]^d $. Hence they only depend on the manifold.

	The constant $ C_1 $ is defined depending on $ g $.
	\begin{itemize}
		\item If $ g $ is non-increasing, then $ C_1 = a_\mathbf{M} $, because $ g(\Lambda \sigma(B)) \leq g( a_\mathbf{M} \Lambda |S|) $.
		\item If $ g $ is non-decreasing, $ C_1 = A_\mathbf{M} $.
	\end{itemize}
	The theorem holds for any family of maps $ F_j $ as in Lemma~\ref{lem:partitions}, and may be chosen specifically for a particular ensemble. Here we assume for each manifold a fixed choice, so that the constants do not depend on this choice. 
\end{remark}

\begin{proof}[Proof of Lemma~\ref{lem:partitions}]
	Let's start with a finite smooth triangulation of the manifold. This means that there is a homeomorphism $ h: \mathbf{M} \to K $ from the manifold onto a simplicial complex $ K $, such that the restriction of $ h^{-1} $ to any of its $ d $-dimensional simplices is smooth and with injective differential. Since this restriction is injective, and the closed simplex is compact, it is bi-Lipschitz. 

   As $ \mathbf{M} $ is compact, its simplicial complex $ K $ is finite, and there is only a finite number of $ d $-dimensional simplices $ K_1, \dots, K_m $. Each one is the image by an affine map of the standard simplex $ \Delta $. Pick now a fixed bi-Lipschitz map $ [0,1]^d \to \Delta $. For instance one can pick a point in each and radially deform $ [0,1]^d $ into $ \Delta $. 
   
   Let's call $ R_i = h^{-1}(K_i) $. We have already seen that there is a bi-Lipschitz map $ F_i: R_i \to K_i \to \Delta \to [0,1]^d $. That its Jacobian is bounded below and above is an easy consequence of this. Finally, the intersection $ R_i \cap R_j $ for $ i \neq j $ has volume zero as it is (at most) a $ (d-1) $-dimensional set.
\end{proof}
Before proving Theorem~\ref{thm:WpManifolds} we need the following lemma.
\begin{lemma}\label{lem:WpLp}
    Consider two finite measures on $ \mathbf{M} $ that we assume are absolutely continuous, with bounded densities $ f_0, f_1 $, with the same mass, and one of them is bounded below $ \inf f_0 = \alpha > 0 $. Then, the Wasserstein distance $ W_p $ is controlled by
    \begin{equation*}
	    W_p(f_0 \sigma, f_1 \sigma) \leq C_p \alpha^{ \frac{1}{p} - 1 } \norm{f_0 - f_1}_{L^p}. 
    \end{equation*}
\end{lemma}
\begin{proof}
	By normalizing, we can assume the measures have mass $ 1 $. From \cite[Lemmas 13 and 14]{borda2025smoothinginequalitiestransportmetrics} we have for $ 1 < p < \infty $ the following bound
	\begin{equation*}
		W_p(f_0 \sigma, f_1 \sigma) \leq p \alpha^{ \frac{1}{p} - 1 } \sup \left\{ \left| \int_{\mathbf{M}} g (f_0 - f_1) d \sigma \right| \;:\; g\in C^\infty(\mathbf{M}), \; \int |\nabla g|^q d \sigma \leq 1  \right\}, 
	\end{equation*}
	where $ \frac{1}{p} + \frac{1}{q} = 1 $. For $ p =1 $, this follows from the Kantorovich duality combined with a standard approximation argument. Now, this supremum is easily bounded by an $ L^p $ norm. Using H\"older,
	\begin{equation*}
		\left| \int g (f_0 - f_1) d \sigma \right| = \left| \int (g - \overline{g}) (f_0 - f_1) d \sigma \right| \leq \norm{g - \overline{g}}_{L^q} \norm{f_0 - f_1 }_{L^p}, 
	\end{equation*}
	where $ \overline{g} = \int g \, d\sigma $ and we used that $ f_0 - f_1 $ has zero mean. The classical Poincaré inequality $ \norm{g - \overline{g}}_{L^q} \leq C_q\norm{\nabla g}_{L^q} $ finishes the argument.
\end{proof}
\begin{proof}[Proof of Theorem~\ref{thm:WpManifolds}]
    We can assume without loss of generality that the density of $ \mathbb{E} \mu_\Lambda $ is bounded above and away from $ 0 $, as for $ \Lambda $ big enough the second hypothesis guarantees this. Let's consider the random measure $ \nu = \sum_{i} \mu_\Lambda(R_i) \frac{\mathbb{E} \mu_\Lambda|_{R_i}}{\mathbb{E} \mu_\Lambda(R_i)} $ so that we can bound 
    \begin{equation*}
	    W_p^p(\mu_\Lambda,  \sigma) \lesssim W_p^p(\mu_\Lambda, \nu) + W_p^p(\nu,  \sigma) \leq  W_p^p(\nu, \sigma) + \sum_{i} W_p^p \left( \mu_\Lambda|_{R_i}, \mu_\Lambda(R_i) \frac{\mathbb{E} \mu_\Lambda|_{R_i}}{\mathbb{E} \mu_\Lambda(R_i)} \right).
    \end{equation*}
    There are no points on $ \partial R_i $ almost surely, as $ \mathbb{E} \mu_\Lambda \ll \sigma $. Each one of the summands on the right naturally translates to $ [0,1]^d $ by the map $ F_i $, where it can be bounded using Theorem~\ref{thm:Theorem4}. We have for any $ j $ and any cube $ S \subset [0,1]^d $ of volume $ |S| \geq \frac{1}{\Lambda}  $ the bound 
    \begin{equation*}
	    \mathbb{E} \left[ \left| F_{j, \#}\mu_\Lambda (S) - \mathbb{E} F_{j, \#}\mu_\Lambda(S) \right|^p  \right] \lesssim \Lambda^{ - \frac{p}{d}  }  |S|^{ \frac{p(d-1)}{d} } g \left( C_1 \Lambda |S|  \right)^p.
    \end{equation*}
    So we have to take the bound for the monotone function $ \tilde{g}(y) = C g(C_1 y) $.

    For the term that is left, we can apply Lemma~\ref{lem:WpLp}. Recall we were writing $ \mathbb{E} \mu_\Lambda = h_\Lambda \sigma $. Hence,
    \begin{align*}
	    W_p^p (\nu, \sigma) & \lesssim  \sum_i \int_{R_i}\left| 1 - h_\Lambda \frac{\mu_\Lambda (R_i)}{\mathbb{E} \mu_\Lambda(R_i)}  \right|^p d \sigma  \\
				&\lesssim \sum_i \int_{R_i} \left| 1- h_\Lambda\right|^p d \sigma +      \mathbb{E} \mu_\Lambda(R_i)^{1-p} \left| \mathbb{E} \mu_\Lambda (R_i) - \mu_\Lambda(R_i) \right|^p .
    \end{align*}
    The integrals are bounded by $ \Lambda^{- \frac{p}{d} } $ by the estimate on $ |1-h_\Lambda|$. For the second terms, once we take the expectation we can apply the first hypothesis, since $ R_i \in \mathcal{P} $. Hence a term with $ \Lambda^{- \frac{p}{d} } g(\Lambda \sigma(R_i))^p \lesssim \Lambda^{- \frac{p}{d} } g(C_1 \Lambda)^p $ appears:
    \begin{equation*}
	\mathbb{E} W_p^p (\nu, \sigma) \lesssim \Lambda^{- \frac{p}{d} } \left( 1 + g(C_1 \Lambda) \right)^p . 
    \end{equation*}
    Combining both parts, we finish the proof.
\end{proof}

The $ p $-moments of hypothesis 1 often can only be computed in the case $ p=2 $. When $ 1\leq p < 2$, one could use Jensen's inequality to obtain a bound from the variance, but this still leaves unanswered the more interesting case of $ p>2 $. In \cite{butez2026wassersteindistancehyperuniformpoint} it is noted that by using concentration arguments one can get the following inequality for DPPs on any space.
\begin{proposition}[{\cite[Proposition 7]{butez2026wassersteindistancehyperuniformpoint}}]
    Fix $ p\geq 1 $. There exists $ \gamma_p $ such that, for any Hermitian determinantal point process $ X $ and any measurable set $ B $ such that $ \mathbb{E} \left[ X(B) \right]  $ is finite, we have
    \begin{equation*}
	    \mathbb{E} \left[ \left| X(B) - \mathbb{E}[X(B)] \right|^p  \right] \leq \gamma_p \left( 1 + \Var (X(B))^{ \frac{p}{2} } \right).  
    \end{equation*}
\end{proposition}
Notably, this implies that if we prove hypothesis 1 for $ g(t) \propto t^{- \varepsilon} $, $\varepsilon > 0 $, and $ p =2 $, the hypothesis is also satisfied for any $ p $ with the same power exponent, which implies the sharp asymptotic on the whole range $ p \geq 1 $.

\begin{corollary}\label{cor:WpDPPs}
    Consider the points drawn from a finite projection Hermitian DPP $ \chi_N $ on a compact Riemannian manifold $ \mathbf{M} $, and assume that the following hypotheses hold:
    \begin{enumerate}
	    \item There is some $ \varepsilon>0 $ such that for any set $ B \in  \mathcal{P} $, 
		    \begin{equation*}
		        \mathbb{E} \left[ \left| \mu_N(B) - \mathbb{E} \mu_N (B) \right|^2  \right] \lesssim N^{ -\frac{2}{d} - \varepsilon  }  \sigma(B)^{ 2\frac{d-1}{d}   - \varepsilon }.
		    \end{equation*}
	    \item The expected density is close to the uniform probability $ \mathbb{E} \mu_N = h_N \sigma $,  $ \norm{h_N - 1}_{\infty} \leq C N^{- \frac{1}{d} } $.
    \end{enumerate}
    Then, for any $ p \geq 1 $, 
    \begin{equation*}
	    \mathbb{E} \left[ W_p^p (\mu_N, \sigma) \right] \leq C N^{- p /d},
    \end{equation*}
    where the constant $ C $ depends on $ p $, the multiplicative constants of the hypothesis, and the manifold.
    
\end{corollary}
\begin{remark}
	Because we are working with empirical measures of point processes with a fixed number of points, hypothesis 1 may be rewritten as 
    \begin{equation*}
	    \Var \left( N_B \right)  \lesssim \left( N \sigma(B) \right)^{2 \left( \frac{d-1}{d}  \right) - \varepsilon}.   
    \end{equation*}
    A key property of the sets $ B \in \mathcal{P} $ is that they satisfy $ \sigma(B) \approx |\partial B|^{2} $. This is because they are deformations under bi-Lipschitz maps of squares $ S $, so the equality $ 16 |S| = |\partial S|^2 $ is preserved (modifying the multiplicative factors). In dimension $ d $ it holds $ \sigma(B) \approx |\partial B|^{ \frac{d}{d-1} } $. This is needed as for many point processes, one can bound the number variance in terms of the boundary length, so this observation allows us to use these results.
\end{remark}

\subsection{Spherical ensemble}
Let $ X_N = \left\{ x_1, \dots, x_N \right\}  $ be random points from the spherical ensemble. Then the number variance has the limit 
\begin{equation*}
	\lim_{N \rightarrow \infty} \frac{\Var X_N(B)}{\sqrt{N}} = \frac{1}{4 \pi \sqrt{\pi}} |\partial_* B|,   
\end{equation*}
as shown in \cite[Theorem 2.6]{levi2023linear}. The essential boundary $ \partial_* $ is the standard boundary $ \partial $ for regular enough sets, like the ones in $ \mathcal{P} $. The argument behind this result also proves an inequality that is uniform in the set $ B $. Denote by $ \omega_d $ the volume of $ \mathbb{S}^d $.

\begin{proposition}[{\cite[Proposition 2.15]{levi2023linear}}]
Let $d\geq 1$, $\varrho:(0, \pi) \to \mathbb{R}^+$ a non-negative measurable function, and define
\begin{equation*}
Q(\varrho) = \frac{\omega_{d-1}}{\omega_{d}} \int_0^\pi \varrho(r) \sin^{d-1} (r) \, dr.
\end{equation*}
If $f\in BV(\mathbb{S}^d)$, then
\begin{equation*}
I_{d, 1} (\varrho, f) = \iint \frac{|f(x)-f(y)|}{d(x, y)} \varrho(d(x, y)) \, d\sigma(x) \, d\sigma(y) \leq K_d Q(\varrho) [f]_{BV}.
\end{equation*}
\end{proposition}
For the spherical ensemble one takes $\varrho(d(x, y)) = \frac{1}{2} |K(x, y)|^2 d(x, y)$. The following lemma studies the constant $ Q(\varrho) $ depending on $ N $. 

\begin{lemma}[{\cite[Lemma 2.16]{levi2023linear}}]
Let
\begin{equation*}
C_{1, N} = \frac{1}{\sqrt{N}} \int_{\mathbb{S}^2} |K_N(x, y)|^2 d(x, y) \, d \sigma(x).
\end{equation*}
Then, $C_{1, N} \to \sqrt{\pi}$ and $\varrho_{1,N}(r) = \frac{1}{C_{1, N}} \frac{1}{\sqrt{N}} K_N(r)^2 r$ is a sequence of radial mollifiers.
\end{lemma}

\begin{lemma}\label{lem:var-spherical}
Let $ B \subset \mathbb{S}^2 $ be a measurable set, then 
\begin{equation*}
\Var X_N(B) \lesssim \sqrt{N} |\partial_* B|.
\end{equation*}
\end{lemma}
\begin{proof}
	This follows from the previous results, after noticing that the constants $ Q(\varrho) $ and $ \sqrt{N} C_{1, N} $ are proportional, combined with the fact that $ [\carac_B]_{BV} = |\partial_* B| $.
\end{proof}
\begin{proof}[Proof of Theorem~\ref{thm:spherical}]
	We can apply Corollary~\ref{cor:WpDPPs} with exponent $ \varepsilon = \frac{1}{2}  $, that is, Lemma~\ref{lem:var-spherical} implies for $ B \in \mathcal{P} $ the bound
	\begin{equation*}
		\Var (N_B) \lesssim \left( N \sigma(B) \right)^{1 - \varepsilon}. 
	\end{equation*}
	
\end{proof}

\subsection{Spherical Gaussian Analytic Functions}

The objective of this section is to prove the following estimate:

\begin{theorem}\label{thm:GAF-pmoments}
For any $p\geq 1$, there exists $\varepsilon_0 > 0$ such that for all $ B \in \mathcal{P} $ it holds
\begin{equation*}
\mathbb{E} \left| N_B - N\sigma(B) \right|^p \leq C_p \left( N\sigma(B) \right)^{\frac{p}{2} - \varepsilon_0}.
\end{equation*}
The constants are uniform on $ N $ and $ B\in \mathcal{P} $.
\end{theorem}

We will often abbreviate $m \coloneqq N\sigma(B)$. We also write $\|X\|_p = \sqrt[p]{\mathbb{E}|X|^p}$ for $X$ a random variable $X= X(z_1, z_2, \dots, z_N)$.

One might expect this to be easy to prove, given that papers like \cite{butezLargeDeviations,shiffman_zelditch_zrebiec_2008} have bounds of the type
\begin{equation*}
\mathbb{P}\left( |N_B - m| > \delta N \right) \leq C e^{-cN^2}.
\end{equation*}
Nonetheless, extracting or bounding the dependence on the set $ B $ of the constants seems too delicate to be practical.

The outline of the argument to prove Theorem~\ref{thm:GAF-pmoments} is as follows:
\begin{itemize}
    \item Get a crude bound $\|N_B - m\|_q \leq C_q (1 +\sqrt{N} |\partial B|)$ for $q \geq 2$.
    \item Get a sharp bound $\Var N_B \leq C (1 +\sqrt{N} |\partial B|)$.
    \item Interpolate between the two bounds.
\end{itemize}
This interpolation is needed to replace Corrollary~\ref{cor:WpDPPs}, as the zeros are not a DPP and hence we cannot use the concentration argument.

We will assume that $B$ is a Jordan domain with rectifiable boundary. Notice that the sets in $ \mathcal{P} $ do satisfy this condition. We also often identify sets on $\mathbb{C}$ and $\mathbb{S}^2$.

Let $T_t = \{x \in \mathbb{S}^2 : d(x, \partial B) < t\}$ be a tubular neighbourhood of the boundary. Then we have the general bound:

\begin{lemma}\label{lem:tubular}
$\sigma(T_t) \leq  t |\partial B| + t^2 $.
\end{lemma}

\begin{proof}
Let $\partial B$ be parametrized by arc length, and put $n$ points $P_1, \dots, P_n$ in it by leaving a distance of length $t$ between them. There are at most $n \leq \frac{|\partial B|}{t} + 1$ points before we get back to the original point.

Then, because $T_t \subset \bigcup B(P_i, 2t)$ and $\sigma(B(P_i, 2t)) \leq \frac{1}{4}  (2t)^2$ we get the result.
\end{proof}

\begin{lemma}\label{lem:GAF-crude}
For $q \geq 1$ and $B \subseteq \mathbb{S}^2$ a Jordan domain with rectifiable boundary, 
\begin{equation*}
\|N_B - m\|_q \leq C_q (1+ \sqrt{N} |\partial B|).
\end{equation*}
\end{lemma}

\begin{proof}
Start from the formula
\begin{equation*}
\sum_j \varphi(z_j) - N \int \varphi \, d\sigma = \int_{\mathbb{S}^2} \Delta_{\mathbb{S}^2} \varphi \log |\hat{f}|^2 \, d \sigma
\end{equation*}
for $\varphi \in C_c^2(\mathbb{S}^2)$. See \cite[Section 3.5 and eq.~(2.4.4)]{HKPV} for the details. We will use that $\hat{f}(z) = \dfrac{f(z)}{(1+|z|^2)^{N/2}} $ has a standard complex Gaussian distribution $N_{\mathbb{C}}(0,1)$. We are denoting the Laplacian on $ \mathbb{S}^2 $ in complex coordinates as $\Delta_{\mathbb{S}^2} = \frac{1}{4} (1+|z|^2)^2 \Delta_\mathbb{C}$.

For $\xi \sim N_{\mathbb{C}}(0,1)$ a standard Gaussian, the random variable $\log|\xi|$ has finite $q$-moments:
    \begin{equation*}
    c_q = \| \log|\xi| \|_q = \frac{1}{2} \left( \int_0^{+\infty} |\log t|^q e^{-t} \, dt \right)^{1/q} < \infty.
    \end{equation*}
Hence, for $\varphi \in C^2_c(\mathbb{S}^2)$ we can use Minkowski's integral inequality to get
\begin{equation}\label{eq:aux1}
    \Big\| \sum_j \varphi(z_j) - N \int \varphi \, d\sigma \Big\|_q \leq 2 \int |\Delta_{\mathbb{S}^2} \varphi| \, \| \log|\hat{f}| \|_q \, d\sigma = 2c_q \int |\Delta_{\mathbb{S}^2} \varphi| \, d \sigma.
    \end{equation}

Let $\delta > 0$ be small enough and mollify on the sphere by
\begin{equation*}
K_\delta(x, y) = C_\delta \, h\left( \frac{d(x,y)^2}{\delta^2} \right),
\end{equation*}
for an arbitrary fixed smooth function $h : [0, +\infty) \to [0, +\infty)$, with $\operatorname{supp} h \subset [0, 1)$ and $h(0) = 1$. The constant $C_\delta$ is chosen so that $\int K_\delta(x,y) \, d \sigma(y) = 1$.

Notice that $\sup_x \int |\Delta_x K_\delta(x,y)| \, d\sigma(y) \leq \dfrac{C_0}{\delta^2}$. This is because $ |\Delta_x K_\delta(x , y)| \lesssim \delta^{-4} $ is supported in a ball of area $ \approx \delta^2 $.

For any measurable set $E \subset \mathbb{S}^2$, the function $(K_\delta * \carac_E)(x) = \int K_\delta(x,y) \carac_E(y) \, d \sigma(y)$ is smooth and takes values in $[0, 1]$. We can then consider
\begin{equation*}
    \varphi_+ = K_\delta * \carac_{B \cup T_\delta}, \qquad \varphi_- = K_\delta * \carac_{B \setminus T_\delta}.
    \end{equation*}
    They are smooth functions and satisfy the inequality $\varphi_- \leq \carac_{B} \leq \varphi_+$, so it is natural to apply \eqref{eq:aux1}. If $x \notin T_{2\delta}$, both $\varphi_\pm$ are locally constant, and hence their Laplacians are $\Delta \varphi_\pm = 0$.
    In the region that is left
    \begin{equation*}
    \int_{T_{2\delta}} |\Delta \varphi_\pm| \, d\sigma \leq \frac{C_0}{\delta^2} \sigma(T_{2\delta}) \lesssim \frac{1}{\delta^2}\left( \delta \cdot |\partial B| + \delta^2\right) = \frac{|\partial B|}{\delta} + 1.
    \end{equation*}
Write now
\begin{equation*}
	X_{\pm} \coloneqq N \left( \int \varphi_{\pm} d \sigma- \sigma(B) \right), \qquad Y_\pm \coloneqq \sum_{j=1}^N \varphi_\pm(z_j) - N \int \varphi_\pm \, d\sigma.
\end{equation*}

Then, $N_B - N\sigma(B) = \sum_{j=1}^N \carac_B(z_j) - N \int \carac_B \, d\sigma$ can be controlled by
\begin{equation*}
X_- + Y_- \leq N_B - N\sigma(B) \leq X_+ + Y_+.
\end{equation*}
This means it can be bounded by
\begin{equation*}
|N_B - N\sigma(B)| \leq |X_+| + |Y_+| + |X_-| + |Y_-|.
\end{equation*}
By the previous computations,
\begin{equation*}
\|Y_\pm\|_q \lesssim \int |\Delta \varphi_\pm| \, d\sigma \lesssim \frac{|\partial B|}{\delta} + 1.
\end{equation*}
Also, $|X_+| \leq N \int_{T_{2\delta}} \varphi_+ \, d\sigma \leq N \sigma(T_{2\delta}) \lesssim N \delta |\partial B| +N \delta^2$, and similarly for $ |X_-| $.

Combining it all together and letting $ \delta = N^{- \frac{1}{2} } $,
\begin{equation*}
\|N_B - N\sigma(B)\|_q \lesssim \frac{|\partial B|}{\delta} +1 + N\delta |\partial B| + N \delta^2 \approx \sqrt{N} |\partial B| + 1.
\end{equation*}
\end{proof}

\begin{lemma}\label{lem:GAF-variance}
	Let $ B \subset \mathbb{S}^2 $ be a Jordan domain with rectifiable boundary. Then,
\begin{equation*}
\Var(N_B) = \|N_B - N\sigma(B)\|_2^2 \lesssim 1+ \sqrt{N} |\partial B|.
\end{equation*}
\end{lemma}
Since now we need to be sharp on the exponent while keeping track of the dependence on the set $B$, this argument is considerably more delicate. The route we will take to prove it is by means of the following technical lemma. The densities are considered on the sphere, i.e. with respect to $ \sigma $.

\begin{lemma}\label{lem:correlation}
For $x, y \in \mathbb{S}^2$,
\begin{equation*}
|\rho_2(x,y) - \rho_1(x)\rho_1(y)| \leq C N^2 e^{-cN \, d(x,y)^2}.
\end{equation*}
\end{lemma}

\begin{proof}[Proof of Lemma~\ref{lem:GAF-variance}]
Notice first that for any $x \in \mathbb{S}^2$
\begin{equation*}
\rho_1(x) + \int_{\mathbb{S}^2} \left( \rho_2(x,y) - \rho_1(x)\rho_1(y) \right) d\sigma(y) = 0.
\end{equation*}
This is a consequence mainly of the covariance formula for bounded functions $h_1, h_2$:
\begin{multline*}
\operatorname{Cov}\left( \sum_{j=1}^N h_1(z_j), \sum_{j=1}^N h_2(z_j) \right) \\
= \int h_1 h_2 \rho_1\, d\sigma + \iint h_1(x) h_2(y) \left( \rho_2(x,y) - \rho_1(x)\rho_1(y) \right) d\sigma \, d\sigma.
\end{multline*}
Now, for $h_2 \equiv 1$, $\sum h_2(z_j) = N$ is a deterministic value, so its covariance must be $0$. Therefore, for any bounded function $h_1$
\begin{equation*}
\int h_1(x) \left[ \rho_1(x) + \int \left( \rho_2(x,y) - \rho_1(x)\rho_1(y) \right) d \sigma(y) \right] d\sigma(x) = 0.
\end{equation*}
By continuity, the bracket must be identically $0$.

For a function $ \carac_B $, writing the variance and using Lemma~\ref{lem:correlation} we get
\begin{align*}
\Var N_B &= \int_B \rho_1 \, d\sigma + \iint_{B \times B} \left( \rho_2(x,y) - \rho_1(x)\rho_1(y) \right) d\sigma \, d\sigma \\
&= \int_B \left[ \rho_1(x) + \int_B \left( \rho_2(x,y) - \rho_1(x)\rho_1(y) \right) d\sigma(y) \right] d\sigma(x) \\
&= -\int_B \int_{B^c} \left( \rho_2(x,y) - \rho_1(x)\rho_1(y) \right) d\sigma(x) \, d\sigma(y) \\
& \lesssim N^2 \int_B \int_{B^c} e^{-cN \, d(x,y)^2} \, d\sigma(x) \, d\sigma(y).
\end{align*}

Now, let $\delta(x) = d(x, \partial B)$, so that $B^c \subseteq \{y : d(x,y) \geq \delta(x)\}$ and hence
\begin{align*}
\Var(N_B) & \lesssim N^2 \int_B \int_{d(x,y) \geq \delta(x)} e^{-cN \, d(x,y)^2} \, d\sigma(x) \, d\sigma(y) \\
&= N^2 \frac{1}{2}  \int_B \int_{\delta(x)}^{\pi} e^{-cNt^2} \sin(t) \, dt \, d\sigma(x) \\
&\lesssim N^2 \int_B \int_{\delta(x)}^{+\infty} e^{-cNt^2} t \, dt \, d\sigma(x) = N^2 \int_B \int_0^{+\infty} \carac_{t > \delta(x)} e^{-cNt^2} t \, dt \, d\sigma(x) \\
&\leq N^2 \int_0^{+\infty} t e^{-cNt^2} \sigma(T_t) \,dt \lesssim N^2 \int_0^{+\infty} t e^{-cNt^2} \left( t |\partial B| + t^2 \right) dt \\
& = N^2 \int_0^{+\infty} \frac{s}{\sqrt{N}} e^{-cs^2} \left( \frac{s}{\sqrt{N}} |\partial B| + \frac{s^2}{N} \right) \frac{ds}{\sqrt{N}} \\
&\lesssim |\partial B| \sqrt{N} + 1,
\end{align*}
where it has been used the change of variables $ s = \sqrt{N} t $.
\end{proof}
Let's prove the $ \rho_2 $ estimate.
\begin{proof}[Proof of Lemma~\ref{lem:correlation}]
	Using \cite[Corollary 3.4.2]{HKPV} one can compute $ \rho_2 $ with respect to the Lebesgue measure (on $ \mathbb{C} $) as 
\begin{equation*}
\rho_2^{\mathrm{Leb}}(z_1,z_2) = \frac{\operatorname{per}(C - BA^{-1}B^*)}{\det(\pi A)},
\end{equation*}
for the matrices, with $i, j \in \{1, 2\}$,
\begin{align*}
A_{ij} &= K(z_i, z_j) \\
B_{ij} &= \mathbb{E} f'(z_i) \overline{f(z_j)} = \partial_z K(z_i, z_j) \\
C_{ij} &= \mathbb{E} f'(z_i) \overline{f'(z_j)} = \partial_z \partial_{\bar{w}} K(z_i, z_j).
\end{align*}
After computing this and lifting it to the sphere through $ z_1\mapsto x, z_2 \mapsto y $, we see that
\begin{equation*}
	\rho_2(x, y) = \rho_2^{d \sigma} (x, y) = \rho_2^{\mathrm{Leb}}(z_1, z_2) \pi (1+|z_1|^2)^2  \pi (1+|z_2|^2)^2 .
\end{equation*}
Here, the point process is rotation invariant and therefore so is $ \rho_2 $. So we can take $ z_1 = 0 $, and $ z_2=r $ in order to write
\begin{equation*}
	\rho_2(x, y) = \rho_2^{\mathrm{Leb}}(0, r) \pi^2 (1+r^2)^2, \qquad r = \tan \frac{d(x, y)}{2}. 
\end{equation*}
Let's write $ S \coloneqq 1+r^2 $. After doing the computations we see that 
\begin{equation*}
\rho_2 - \rho_1^2 = N^2 \left[ \frac{S^N}{S^N - 1} \left( 1 - \frac{Nr^2}{S^N - 1} \right)^2 + \frac{S^2}{S^N - 1} \left( 1 - \frac{Nr^2 S^{N-1}}{S^N - 1} \right)^2 - 1 \right].
\end{equation*}
Let's consider the expression inside the square brackets,
\begin{equation}\label{eq:Tn1}
    T_N \coloneqq \frac{\rho_2 - \rho_1^2}{\rho_1^2} = \frac{S^N}{S^N - 1} \left( 1 - \frac{Nr^2}{S^N - 1} \right)^2 + \frac{S^2}{S^N - 1} \left( 1 - \frac{Nr^2 S^{N-1}}{S^N - 1} \right)^2 - 1 .
\end{equation}

This computation can also be checked in \cite[Section 2]{torre_marzo_2024}. What we want to prove is $|T_N| \lesssim e^{-cN \, d(x,y)^2}$. That is, it is sufficient to prove $|T_N| \lesssim (1 + r^2)^{-\frac{N}{4}} = S^{-N/4}$.

Expanding the first square of \eqref{eq:Tn1}, we obtain the alternative expression for $ T_N $,
\begin{equation}\label{eq:Tn2}
T_N = \frac{1}{S^N - 1} + \left( 1 + \frac{1}{S^N - 1} \right) \left( \frac{Nr^2}{S^N - 1} \right) \left( \frac{Nr^2}{S^N - 1} - 2 \right) + \frac{S^2}{S^N - 1} \left( 1 - \frac{Nr^2 S^{N-1}}{S^N - 1} \right)^2 .
\end{equation}
We are going to separate three cases:
\begin{itemize}
    \item Regime I (the very close points): $r^2 \leq \frac{1}{N}$.
    \item Regime II (the close points): $\frac{1}{N} \leq r^2 \leq 1$.
    \item Regime III (the separated points): $r^2 \geq 1$.
\end{itemize}

Notice that in general, using Bernoulli's inequality, $ S^N - 1 = (1 + r^2)^N - 1 \geq Nr^2 $ and $\dfrac{Nr^2}{S^N - 1} \leq 1$.

\textbf{Regime I:} It is assumed $Nr^2 \leq 1$. Using \eqref{eq:Tn1},
\begin{equation*}
|T_N| \leq 1 + \frac{S^N}{(S^N - 1)^3} \left( S^N - 1 - Nr^2 \right)^2 + \frac{S^2}{(S^N - 1)^3} \left| S^N - 1 - Nr^2 S^{N-1} \right|^2 .
\end{equation*}
Because $\binom{N}{k} r^{2k} \leq \frac{N^k}{k!} r^{2k} = \frac{(Nr^2)^k}{k!}$ we have
\begin{align*}
0 \leq S^N - 1 - Nr^2 = (1 + r^2)^N - 1 - Nr^2 &= \sum_{k=2}^N \binom{N}{k} r^{2k} \leq \sum_{k=2}^N \frac{(Nr^2)^k}{k!} \leq (Nr^2)^2 (e - 2).
\end{align*}
Using the identity $k \binom{N}{k} = N \binom{N-1}{k-1}$ one also shows that
\begin{align*}
	-\left( S^N - 1 - Nr^2 S^{N-1} \right) &= \sum_{k=1}^N (k-1) \binom{N}{k} r^{2k}, \\
\left| S^N - 1 - Nr^2 S^{N-1} \right| &\leq \sum_{k=2}^N \frac{(k-1) N^k}{k!} r^{2k} \leq (Nr^2)^2 \sum_{k \geq 2} \frac{1}{k \cdot (k-2)!} \leq (Nr^2)^2 \frac{e}{2}.
\end{align*}
We also have the trivial bounds
\begin{align*}
	S^N - 1 \geq Nr^2, && S^2 \leq 4, && S^N = (1 + r^2)^N \leq e^{Nr^2} \leq e,
\end{align*}
which imply
\begin{equation*}
|T_N| \leq 1 + \frac{e(e-2)^2 (Nr^2)^4}{(Nr^2)^3} + \frac{4 \frac{e^2}{4} (Nr^2)^4}{(Nr^2)^3} \leq 1 + (Nr^2) \left[ e(e-2)^2 + e^2 \right] \leq 13 .
\end{equation*}
On the other hand,
\begin{equation*}
(1 + r^2)^{-N/4} \geq e^{-\frac{Nr^2}{4}} \geq e^{-1/4}.
\end{equation*}
Therefore $|T_N| \leq 13 e^{1/4} (1 + r^2)^{-N/4}$.

\textbf{Regime II:} It is assumed $Nr^2 \geq 1$ and $r \leq 1$.

As $r^2 \leq 1$, $\log(1 + r^2) \geq \frac{r^2}{2}$ and we have
\begin{align*}
    S^N = e^{N \log(1 + r^2)} \geq e^{\frac{Nr^2}{2}} \geq e^{1/2}, \qquad S^N - 1 = S^N \left( 1 - \frac{1}{S^N} \right) \geq S^N (1 - e^{-1/2}) \gtrsim e^{\frac{Nr^2}{2}}.
\end{align*}
We also have the trivial bounds $ S \leq 2 $ and $ \frac{S^N}{S^N - 1} = 1 + \frac{1}{S^N - 1} \lesssim 1$. This bounds \eqref{eq:Tn2} by
\begin{align*}
|T_N| &\leq \frac{1}{S^N - 1} + \left( 1 + \frac{1}{S^N - 1} \right) \left( \frac{Nr^2}{S^N - 1} \right) \left( 2 - \frac{Nr^2}{S^N - 1} \right) + \frac{S^2}{S^N - 1} \left( 1 + \frac{N^2 r^4 S^{2N-2}}{(S^N - 1)^2} \right) \\
&\lesssim e^{-\frac{Nr^2}{2}} + Nr^2 e^{-\frac{Nr^2}{2}} + (Nr^2)^2 e^{-\frac{Nr^2}{2}} \lesssim e^{-\frac{Nr^2}{4}} \leq (1 + r^2)^{-N/4},
\end{align*}
where at the end we used that $(1 + r^2)^N \leq e^{Nr^2}$.

\textbf{Regime III:} The final case is $r \geq 1$. This implies that $S = (1 + r^2) \geq 2$. Also, $r^2 \leq S$. Hence,
\begin{equation*}
S^N = (1 + r^2)^N \geq 2 \implies S^N - 1 \geq \frac{1}{2} S^N \implies \frac{1}{S^N - 1} \leq 2 \frac{1}{S^N}.
\end{equation*}
We then bound each term in \eqref{eq:Tn2} by:
\begin{align*}
\frac{S^2}{S^N - 1} \frac{N^2 r^4 S^{2N-2}}{(S^N - 1)^2} &= \frac{N^2 r^4 S^{2N}}{(S^N - 1)^3} \leq 8 N^2 S^{2-N}, \\
\frac{S^2}{S^N - 1} &\leq 2 S^{2-N}, \\
\left| \frac{Nr^2}{S^N - 1} - 2 \right| \left( \frac{Nr^2}{S^N - 1} \right) \left( 1 + \frac{1}{S^N - 1} \right) &\leq 2 \cdot NS \cdot 2 S^{-N} \cdot \frac{S^N}{S^N - 1} \\
&\leq 8N S^{1-N} \leq 4N S^{2-N}, \\
\frac{1}{S^N - 1} &\leq 2 S^{-N} \leq \frac{1}{2} S^{2-N}.
\end{align*}
Hence,
\begin{equation*}
|T_N| \lesssim N^2 S^{2-N} = \left[ N^2 S^{2 - \frac{3}{4}N} \right] S^{-N/4} \lesssim S^{-N/4} .
\end{equation*}
In all three cases we have concluded that for $r > 0$, $N \geq 3$,
\begin{equation*}
|T_N(r)| \lesssim (1 + r^2)^{-N/4}.
\end{equation*}
As $S^{ - \frac{N}{4} } = \cos( \frac{d(x, y)}{2} )^{ \frac{N}{2} }$, using that $\cos u \leq e^{- \frac{u^2}{2} }$ for $ 0 \leq u \leq \frac{\pi}{2}  $, we conclude
\begin{equation*}
|\rho_2(x,y) - \rho_1(x)\rho_1(y)| \lesssim N^2 e^{-N \, d(x,y)^2/16}.
\end{equation*}
The cases $ N=1, 2 $ follow by increasing (if needed) the multiplicative constant.
\end{proof}

\begin{proof}[Proof of Theorem~\ref{thm:GAF-pmoments}]
	Each set $ B \in \mathcal{P} $ is a Jordan domain with rectifiable boundary, so notably one can apply Lemmas~\ref{lem:GAF-crude} and \ref{lem:GAF-variance}. This means that for $ p > 2 $, fix $ q > p $ and use the log-convexity of the $ L^p $ norms to get
\begin{equation*}
\|X\|_p \leq \|X\|_2^{1-t} \|X\|_q^t, \qquad t = \dfrac{1/2 - 1/p}{1/2 - 1/q} \in (0, 1).
\end{equation*}
Hence consider the random variable $ X = N_B - m $ and apply the Lemmas to obtain 
\begin{align*}
\mathbb{E} |N_B - m|^p & \lesssim \left(1+ \sqrt{N} |\partial B| \right)^{\frac{1}{2}(1-t)p} \, \left(1+ \sqrt{N} |\partial B| \right)^{tp} = \left(1+ \sqrt{N} |\partial B| \right)^\alpha
\end{align*}
for the exponent $\alpha = p \dfrac{1+t}{2} < p$. Now, using that for $ B \in \mathcal{P} $ we have that $ |\partial B| \approx \sigma(B)^{ \frac{1}{2} } $ and $ \sigma(B) N \gtrsim 1 $ we get the bound as stated in the Theorem.

The other case $ 1 \leq p \leq 2 $ follows easily from Jensen's inequality combined with the variance estimate of Lemma~\ref{lem:GAF-variance},
\begin{equation*}
	\mathbb{E} \left| N_B - N \sigma(B) \right|^p \leq C_p \left( 1 + \sqrt{N}|\partial B| \right)^{ \frac{p}{2} } \lesssim \left( N \sigma(B) \right)^{ \frac{p}{4} }. 
\end{equation*}
\end{proof}
\begin{proof}[Proof of Theorem~\ref{thm:GAF}]
	Because of Theorem~\ref{thm:GAF-pmoments} one can apply Theorem~\ref{thm:WpManifolds} with the function $ g(s) = C s^{- \frac{\varepsilon_0}{p} } $ in order to get the sharp asymptotic. 
\end{proof}

\subsection{Harmonic ensemble}

In order to bound the variance in the harmonic ensemble, we require the following tail estimate.
\begin{lemma}\label{lem:spectral-projector-tail}
    For $ r\geq 0 $ and any $ x\in \mathbf{M} $, 
    \begin{equation*}
	    \int_{d(x, y) \geq r} \left| K_L(x, y) \right|^2 d\sigma(y) \leq C_\mathbf{M} \frac{L^d}{1+Lr}. 
    \end{equation*}
\end{lemma}
\begin{proof}
The case $r \leq \frac{1}{L}$ follows from the projection bound:
\begin{equation*}
\int_{d(x,y)\geq r} |K_L(x, y)|^2 \, d\sigma(y) \leq K_L(x, x) \lesssim L^d \leq 2 \frac{L^d}{1+ Lr}.
\end{equation*}

Consider now the case with $\frac{1}{L} \leq r \leq 1$. Fix an even Schwartz function $\rho$ with $\widehat{\rho} \in C^\infty_c (-1, 1)$, $\int_\mathbb{R} \rho = 1$. Define then $\rho_r(s) = r \rho(rs)$ and $F_{L,r} = \carac_{[-L,L]} * \rho_r$.

Given a function $ f(t) $ we identify this function with its kernel with respect to the half Laplacian operator $ \sqrt{- \Delta} $, that is, with 
\begin{equation*}
	F(x, y) = \sum_{j} f(\lambda_j) \phi_j(x) \overline{\phi}_j(y).
\end{equation*}
For instance, we were already working with $ \carac_{[0, L]}(x, y) = K_L(x, y) $. Each kernel also has an associated (integral) operator 
\begin{equation*}
	F(u) = \int F(x, y) u(y) d\sigma(y) = \sum f(\lambda_j) \langle u, \phi_j \rangle \phi_j(x). 
\end{equation*}
This operator is often written $ F(\sqrt{- \Delta}) $. Using this notation, it is standard to rewrite the operator when $ f $ is an even function as 
\begin{equation*}
	F(\sqrt{- \Delta}) = \frac{1}{2 \pi} \int_{-\infty}^\infty \widehat{f}(t) \cos \left( t \sqrt{ - \Delta} \right) dt.
\end{equation*}
The key advantage of this form is that $ \cos \left( t \sqrt{- \Delta} \right)  $ satisfies a certain wave equation. A more detailed explanation of this topic can be found in \cite{1982FinitePropagation, sikora_2004}. We claim that the finite propagation speed for the wave equation implies that $ F_{L, r}(x, y) = 0 $ when $ d(x, y) \geq r $. More precisely, we can apply \cite[Lemma 3]{sikora_2004} to some $ 0 < r' < r $ with $ \operatorname{supp} \widehat{F}_{L, r} \subset [-r', r'] $ in order to obtain the previous claim.

Consider the following kernel:
\begin{equation*}
G =K_L - F_{L, r}, \qquad g= \carac_{[0,L]} - F_{L, r}.
\end{equation*}
Notice that $G(x,y)= K_L(x,y)$ if $d(x,y)\geq r$, as $F_{L,r}(x,y)=0$ there. We can then bound
\begin{equation*}
\int_{d(x,y)\geq r} |K_L(x,y)|^2 \, d\sigma(y) \leq \int_{\mathbf{M}} |G(x,y)|^2 \, d\sigma(y) = \sum |g(\lambda_j)|^2 |\phi_j(x)|^2.
\end{equation*}
Now, for $s\geq 0$ we have $\carac_{[0,L]}(s)=\carac_{[-L,L]}(s)$. Since $\int_\mathbb{R}\rho_r=1$, this allows us to write
\begin{equation*}
g(s) = \int_\mathbb{R} \Big( \carac_{[-L,L]}(s) - \carac_{[-L,L]}(s-u) \Big) \rho_r(u)\, du .
\end{equation*}
Suppose $|u|<|s-L|$. Then $s-L$ and $(s-u)-L$ are both nonzero and have the same sign, so $s$ and $s-u$ lie strictly on the same side of $L$. In the same way, if $|u|<|s+L|$, they lie strictly on the same side of $-L$. If both conditions hold, the two indicators agree, so the bracket vanishes unless $|u|\geq |s-L|$ or $|u|\geq |s+L|$. Since the bracket is bounded by $1$,
\begin{equation*}
|g(s)| \leq \int_{|u|\geq |s-L|} |\rho_r(u)|\,du + \int_{|u|\geq |s+L|} |\rho_r(u)|\,du \leq 2\int_{|v|\geq r|s-L|} |\rho(v)|\,dv,
\end{equation*}
where we have used that for $s\geq 0$, $|s+L|\geq |s-L|$, so the second integral is at most the first. Because $\rho$ is Schwartz, $|\rho(v)|\leq c_k (1+|v|)^{-k-1}$, so for every $a\geq 0$
\begin{equation*}
\int_{|v|\geq a}|\rho(v)|\,dv \leq 2c_k\int_a^\infty (1+v)^{-k-1}\,dv = \frac{2c_k}{k}(1+a)^{-k}.
\end{equation*}
Take $a=r|s-L|$ to get
\begin{equation*}
|g(s)| = \left| \carac_{[0,L]}(s) - F_{L, r}(s) \right| \leq C_k \frac{1}{(1+r|s-L|)^k}, \quad s\geq 0.
\end{equation*}
Using the local Weyl's law \eqref{eq:LocalWeyl2} we deduce
\begin{align*}
\sum_{m=0}^\infty \sum_{m \leq \lambda_j < m+1} |g(\lambda_j)|^2 |\phi_j(x)|^2 &\lesssim \sum_{m=0}^{\infty} \frac{(1+m)^{d-1}}{(1+r|m-L|)^{2k}} \\
&= \sum_{m=0}^{2L} \frac{(1+m)^{d-1}}{(1+r|m-L|)^{2k}} + \sum_{m>2L} \frac{(1+m)^{d-1}}{(1+r|m-L|)^{2k}}.
\end{align*}

For the first part, using that $r \leq 1$,
\begin{align*}
    \sum_{m=0}^{2L} \frac{(1+m)^{d-1}}{(1+r|m-L|)^{2k}} & \leq (1+2L)^{d-1}\sum_{0 \leq m \leq 2L} (1+r|m-L|)^{-2k} \\
    &\leq (1+2L)^{d-1}\sum_{m\in \mathbb{Z}} (1+r|m-L|)^{-2k}\\
    &\leq (1+2L)^{d-1} \left[ 2+ \int_{\mathbb{R}} (1+r|s-L|)^{-2k} \, d s \right] \\
    & = (1+2L)^{d-1} \left[ 2 + \frac{2}{r(2k-1)} \right] \lesssim \frac{L^{ d-1}}{r}.
\end{align*}

For the second term, if $m>2L$ then $|m-L|\geq \frac{m}{2}$ and hence
\begin{align*}
    \sum_{m>2L} \frac{(1+m)^{d-1}}{(1+r|m-L|)^{2k}} & \leq \sum_{m > 2L} \frac{(1+m)^{d-1}}{(1+ \frac{rm}{2} )^{2k}} \leq 4^k \sum_{m> 2L} \frac{(1+m)^{d-1}}{(1+rm)^{2k}} \\
    & \lesssim \sum_{m> 2L} \int_{m}^{m+1} \frac{(1+s)^{d-1}}{(1+rs)^{2k}} \, ds \leq \int_0^\infty \frac{(1+s)^{d-1}}{(1+rs)^{2k}} \, ds \\
    & = \frac{1}{r} \int_0^\infty \left( 1 + \frac{u}{r} \right)^{d-1} (1+u)^{-2k} \, du \leq r^{-d} \int_0^\infty (1+u)^{d-1-2k} \, du \lesssim r^{-d}.
\end{align*}

The change of variables $u = rs$ uses then that $1+ \frac{u}{r} \leq \frac{1+u}{r}$. We are also imposing the condition $2k>d$, so fix any value satisfying it. Combining both parts,
\begin{equation*}
\int_{d(x,y)\geq r} |K_L(x,y)|^2 \, d\sigma(y) \lesssim \frac{L^{d-1}}{r} + r^{-d}  \lesssim \frac{L^d}{1+Lr}.
\end{equation*}

Finally, the case $1 < r \leq \operatorname{diam}(\mathbf{M})$ follows from applying the case $r=1$, and then worsening the multiplicative constants to include the actual value of $r$:
\begin{equation*}
\int_{d(x,y)\geq r} |K_L(x,y)|^2 \, d\sigma(y) \leq \int_{d(x,y)\geq 1} |K_L(x,y)|^2 \, d\sigma(y) \lesssim \frac{L^d}{1+L} \leq \max(1, \operatorname{diam}(\mathbf{M}))\frac{L^d}{1+Lr}.
\end{equation*}
For $r>\operatorname{diam}(\mathbf{M})$ the region is empty.
\end{proof}

Using this tail estimate we can now bound the variance. This differs from previous results on the literature, like \cite{BELTRAN2016} for instance, which studies the variance over spherical caps on the sphere. Recently, \cite[Theorem 1.4]{beltran2026discrepancy} studies a similar inequality for the variance over metric balls on two-point homogeneous spaces. Also of interest, \cite[Theorem 2.3]{levi2023linear} implies that the order in $ N $ of these inequalities is sharp.

\begin{lemma}[Variance bound for the harmonic ensemble]\label{lem:var-harmonic}
	Let $ B \in \mathcal{P} $ and $ N_B $ denote the number of points in $ B $ drawn from the harmonic ensemble. Then we have
\begin{equation*}
\Var (N_B) \lesssim N \sigma(B) \frac{1+\log \left( 1+N^{ \frac{1}{d} } \sigma(B)^{ \frac{1}{d} } \right) }{N^{ \frac{1}{d} } \sigma(B)^{ \frac{1}{d} }}.
\end{equation*}
\end{lemma}
\begin{proof}
	Write $ \delta_B(x) \coloneqq \inf_{y\notin B} d(x, y) $. Let's start with Lemma~\ref{lem:spectral-projector-tail} and Cavalieri's principle,
\begin{align*}
    \Var(N_B) & \leq \int_{x\in B} \int_{d(x,y)\geq \delta_B(x)} |K_L(x,y)|^2 \, d\sigma(y)\, d\sigma(x) \lesssim N \int_{x\in B} \frac{1}{1+ L \delta_B(x)} \, d\sigma(x) \\
    &= N \int_0^\infty \sigma\left( \left\{ x\in B \;:\; \frac{1}{1+L \delta_B(x)} > t \right\} \right) dt = N \int_0^\infty \frac{\sigma(\{x\in B \;:\; \delta_B(x) < \frac{s}{L} \})}{(1+s)^2} \, ds,
\end{align*}
where in the last step we used the change of variables $s =\frac{1}{t}-1$.

Observe now that for $ B \in \mathcal{P} $, because we are measuring the image of the inner neighbourhood of length $r$ of a cube through a bi-Lipschitz map, we have the bound
\begin{equation*}
	\sigma(\{x\in B \;:\; \delta_B(x) < r\}) \leq \min \left( \sigma(B), C_{\mathbf{M}} \sigma(B)^{ 1-\frac{1}{d} } r \right) \lesssim \min \left( \sigma(B), \sigma(B)^{ 1-\frac{1}{d} } r \right) . 
\end{equation*}
Plugging this in, we split the previous integral at the point $ s = \sigma(B)^{ \frac{1}{d} } L $,
\begin{align*}
    \Var(N_B) & \lesssim  N \left[ \int_0^{\sigma(B)^{ \frac{1}{d}} L } \frac{\sigma(B)^{ 1-\frac{1}{d} } s L^{-1}}{(1+s)^2} \, ds + \int_{\sigma(B)^{ \frac{1}{d}} L }^\infty \frac{\sigma(B)}{(1+s)^2} \, ds \right] \\
			    & \lesssim N \sigma(B) \left[ \frac{\log \left(1 + \sigma(B)^{ \frac{1}{d} }L \right) }{\sigma(B)^{ \frac{1}{d} } L} + \frac{1}{1+ \sigma(B)^{ \frac{1}{d} }L} \right] \lesssim N \sigma(B) \frac{1+\log \left( 1+N^{ \frac{1}{d} } \sigma(B)^{ \frac{1}{d} } \right) }{N^{ \frac{1}{d} } \sigma(B)^{ \frac{1}{d} }}.
\end{align*}
\end{proof}
\begin{proof}[Proof of Theorem~\ref{thm:harmonic}]
	The objective is to apply Corollary~\ref{cor:WpDPPs}. First, we know that for $ t \geq a_\mathbf{M} > 0 $,
	\begin{equation*}
		\frac{1 + \log \left( 1 + t^{ \frac{1}{d} } \right) }{t^{ \frac{1}{d} }} \lesssim t^{- \frac{1}{2d} } ,
	\end{equation*}
	with a multiplicative constant depending on $ d$ and $ a_\mathbf{M} $. So, by Lemma~\ref{lem:var-harmonic}, for $ B\in \mathcal{P} $
	\begin{equation*}
		\Var \left( N_B \right) \lesssim \left( N \sigma(B) \right)^{1 - \frac{1}{2d}  } = \left( N \sigma(B) \right)^{2 \left( \frac{d-1}{d}  \right) - \varepsilon }, 
	\end{equation*}
	with exponent $ \varepsilon = 2 \left( \frac{d-1}{d}  \right) - 1 + \frac{1}{2d} = 1 - \frac{3}{2d}  > 0  $, since $ d\geq 2 $. This resolves the first hypothesis of the Corollary, while the second follows from the local Weyl law \eqref{eq:LocalWeyl}.
	
\end{proof}

\subsection{DPPs on high-dimensional manifolds}
This is the easiest case to prove, as the behaviour of independent identically distributed points would already give a sharp asymptotic.
\begin{proof}[Proof of Theorem~\ref{thm:highdimension}]
	Let's bound the variance by 
	\begin{equation*}
		\Var(N_B) = \iint_{B \times B^c} \left| K(x, y) \right|^2 d\sigma(x) \, d\sigma(y) \leq \int_{B} K(x, x) \, d\sigma(x) \lesssim N \sigma(B) = (N \sigma(B)) ^{2 \left( \frac{d-1}{d}  \right) - \varepsilon },
	\end{equation*}
	for $ \varepsilon = 2 \frac{d-1}{d} - 1 = \frac{d-2}{d} > 0 $ when $ d>2 $. This means that Corollary~\ref{cor:WpDPPs} can be applied.
\end{proof}

\subsection{Other point processes on the torus}

In order to bound the number variance, the key idea is to follow the argument of \cite[Proposition 2.3]{stepanyuk_2020}, but now for $B$ a square rather than a Euclidean ball. This way, we will express the variance as a Fourier series. The following result, proven in \cite{arias2024equidistributionpointsharmonicensemble}, will come in handy.
\begin{lemma}\label{lem:torus1}
	For $ x_1, \dots, x_N $ drawn as in Theorem~\ref{thm:torus} and $ k \neq 0 $,
	\begin{equation*}
	    \mathbb{E} \left| \sum_{j=1}^N e^{2\pi i \langle k, x_j \rangle} \right|^2 \lesssim \min(N, \sqrt{N} |k|).
	\end{equation*}
\end{lemma}
\begin{proof}
    Denote by $ Q_k $ the quantity in the statement that we want to bound. In \cite[Theorem 16]{arias2024equidistributionpointsharmonicensemble} it is argued that $ Q_k \lesssim L \norm{k} $. Recalling that the number of points is of the form $ N \approx L^2 $ and that all norms are equivalent, $ \norm{k} \approx |k| $, this gives half of the inequality. The $ \min $ follows from the standard bound $ Q_k \leq N $ for projection DPPs. 
\end{proof}

\begin{lemma}\label{lem:torus2}
	Let $ B \subset [0,1]^2 $ be an axis-parallel square of side $ 0 < \ell < 1 $. Then for $ x_1, \dots, x_N $ drawn as in Theorem~\ref{thm:torus},
	\begin{equation*}
		\Var \left( N_B \right) \lesssim \sqrt{N |B|} \left( 1 + \log_+ \left( \sqrt{N|B|} \right)  \right).
	\end{equation*}
\end{lemma}
\begin{proof}
	For $ x\in \mathbb{T}^2 $, let $ B(x) $ be the square $ B(x) = [x, x+\ell] = [x^1, x^1+\ell]\times [x^2, x^2+\ell] $. Notice that, as the point process is translation invariant, the variance can be written as 
	\begin{equation*}
		\Var \left( N_B \right) = \mathbb{E} \int \left( \sum_{j=1}^N \carac_{B(x)} (x_j) - N |B|\right)^2 dx.  
	\end{equation*}
	Let's start by computing the Fourier coefficients of $ f_B \colon y \mapsto \carac_{B(x)}(y) $:
	\begin{align*}
		\widehat{f}_B(k) = \int_{B(x)} e^{-2 \pi i \langle k, y \rangle} dy = e^{-2\pi i \langle k, x \rangle} \int_0^\ell \int_0^\ell e^{-2 \pi i \langle k, y \rangle} dy.
	\end{align*}
	A straightforward computation shows that 
	\begin{equation*}
	    \int_0^\ell \int_0^\ell e^{-2 \pi i \langle k, y \rangle} dy = \ell^2 e^{-\pi i \ell (k_1+k_2)} \sinc(\ell k_1) \sinc(\ell k_2) 
	\end{equation*}
	for the $ \sinc $ function normalized as $ \sinc(t) = \frac{\sin \pi t}{\pi t}  $ and $ \sinc(0) = 1 $. This means that we have the expansion (in the $ L^2 $ sense)
	\begin{equation*}
		\carac_{B(x)}(y) = |B| + \sum_{k \in \mathbb{Z}^2 \setminus \{0\}} \ell^2 e^{-\pi i \ell k_1} \sinc(\ell k_1) e^{-\pi i \ell k_2} \sinc(\ell k_2) e^{-2\pi i \langle k, x \rangle} e^{2\pi i \langle k, y \rangle}.
	\end{equation*}
	This is also a Fourier expansion in the variable $ x $, so we can use Parseval to get
\begin{align*}
	\int \left( \sum_{j=1}^N \carac_{B(x)} (x_j) - N |B|\right)^2 dx =
	\sum_{k \in \mathbb{Z}^2 \setminus \{ 0 \} } \ell^4 |\sinc(\ell k_1) \sinc(\ell k_2)|^2 \left| \sum_{j=1}^N e^{2 \pi i \langle k, x_j \rangle} \right|^2.
\end{align*}
Hence, 
\begin{align*}
    \Var \left( N_B \right) =  \sum_{k \in \mathbb{Z}^2 \setminus \{ 0 \} } \ell^4 |\sinc(\ell k_1) \sinc(\ell k_2)|^2 \mathbb{E} \left|\sum_{j=1}^N e^{2 \pi i \langle k, x_j \rangle} \right|^2 .
\end{align*}
	So, after applying Lemma~\ref{lem:torus1} we have to study a series of the type 
	\begin{equation*}
\sum_{k \in \mathbb{Z}^2 \setminus \{0\}} \left| \sinc(\ell k_1) \sinc(\ell k_2) \right|^2 \min(N, \sqrt{N} |k|).
	\end{equation*}
It can be bounded by $ 2 S_1 S_2 $ for the two series
\begin{align*}
	S_1 = \sum_{n\in \mathbb{Z}} |\sinc(\ell n)|^2, \qquad S_2 = \sum_{n\in \mathbb{Z}} |\sinc (\ell n)|^2 \min(N, \sqrt{N} |n|).
\end{align*}

For the first one, apply the Poisson summation formula $\sum_n f(n) = \sum_k \widehat{f}(k)$ to the function $f(x)= \sinc^2(\ell x)\in L^1(\mathbb{R})$. Now, because $\mathcal{F}\left( \sinc^2 \right) = \operatorname{tri}(\xi) = \left( 1-|\xi| \right)_{+}$ we have that $\widehat{f}(k)= \frac{1}{\ell}\operatorname{tri} \left( \frac{k}{\ell} \right)$ vanishes whenever $k\in \mathbb{Z}\setminus\{0\}$. Therefore
\begin{equation*}
S_1 = \sum_n \sinc^2 (\ell n) = \sum_k \widehat{f}(k) = \widehat{f}(0) = \frac{1}{\ell}.
\end{equation*}
For the second series, let's assume that $\sqrt{N} \ell \geq 1$, that is, that the expected number of points on the square is at least $N|B| \geq 1$. Split the series into 3 parts:
\begin{itemize}
    \item For the terms $|n| \leq \frac{1}{\ell}$, use the bounds $\sinc^2 \leq 1$ and $\min \leq \sqrt{N} |n|$ to obtain
    \begin{equation*}
    \sum_{|n| \leq \frac{1}{\ell} } \lesssim \frac{\sqrt{N}}{\ell^2}.
    \end{equation*}
    \item For the middle terms $\frac{1}{\ell} < |n| < \sqrt{N}$ bound $\sinc^2 \leq (\pi \ell n)^{-2}$ and $\min \leq \sqrt{N} |n|$. Then, combined with the inequality $\sum_{n=a}^b \frac{1}{n} \leq \frac{1}{a} + \log\left( \frac{b}{a} \right)$, we have
    \begin{equation*}
    \sum_{ \frac{1}{\ell} < |n| < \sqrt{N} } \frac{\sqrt{N}}{\pi^2 \ell^2 |n|} \lesssim \frac{\sqrt{N}}{\ell^2} \left(1+\log(\ell \sqrt{N})\right).
    \end{equation*}
    \item For the remaining terms, take $\sinc^2 \leq (\pi \ell n)^{-2}$ and $\min \leq N$ to get
    \begin{equation*}
    \sum_{|n| \geq \sqrt{N}} \frac{N}{\pi^2 \ell^2 n^2}  \lesssim \frac{\sqrt{N}}{\ell^2}.
    \end{equation*}
\end{itemize}
Combining these,
\begin{equation*}
S_2 \lesssim \frac{\sqrt{N}}{\ell^2} \left(1+\log \left( \ell \sqrt{N} \right)\right).
\end{equation*}
If instead $\sqrt{N} \ell < 1$, then $\frac{1}{\ell} > \sqrt{N}$ and there are no middle summands. To encapsulate both regimes, we can take the positive logarithm. All in all,
\begin{align*}
	\Var(N_B) \lesssim 2  \ell^4 S_1 S_2 \lesssim \ell \sqrt{N}  \left(1+\log_+ \left( \ell \sqrt{N} \right)\right)=  \sqrt{N |B|} \left( 1 + \log_+ \left( \sqrt{N|B|} \right)  \right).
\end{align*}

\end{proof}
\begin{proof}[Proof of Theorem~\ref{thm:torus}]
	This theorem will be proven using that $ W_{p, \mathbb{T}^2} \leq W_{p, [0,1]^2} $, and then we will apply the original results from \cite{butez2026wassersteindistancehyperuniformpoint}, as already remarked there. This simplification is necessary, because we have bounded the variance only for actual squares, and deforming them slightly by considering the sets in $ \mathcal{P} $ would break this approach. 

	More formally, Lemma~\ref{lem:torus2} implies that for $ B \subset [0,1]^2 $ a square of area $ |B| \geq \frac{1}{N}  $
	\begin{equation*}
		\Var(N_B) \lesssim \left( N |B| \right)^{1 - \frac{1}{4} }. 
	\end{equation*}
	Therefore, we can apply \cite[Corollary 6 and Proposition 7]{butez2026wassersteindistancehyperuniformpoint} to obtain the bound. 
\end{proof}
\section*{Acknowledgments}
The author has been supported by the grant ``Ayudas para contratos predoctorales para la formación de doctores 2022'', by the Agencia Estatal de Investigación and by the FSE+, project PID2021-123405NB-I00; and by the project PID2024-160033NB-I00.

\textbf{LLM usage disclosure:} Large Language Models were used as a supplementary tool during the development of this manuscript, primarily in the process of revision and troubleshooting. All AI-generated suggestions were treated strictly as advisory, and the author rigorously reviewed, adapted, and mathematically verified all outputs independently, taking full responsibility for the final content and validity of this work.

\printbibliography

\end{document}